\documentclass[11pt,reqno]{amsart}

\usepackage[utf8]{inputenc}
\usepackage[T1]{fontenc}
\usepackage{amsmath,amssymb,amsthm,mathrsfs}

\usepackage[margin=1.1in]{geometry}
\usepackage[protrusion=true,expansion=false]{microtype}
\usepackage{hyperref}
\usepackage{xcolor}
\hypersetup{colorlinks=true, linkcolor=blue!50!black, citecolor=blue!50!black, urlcolor=blue!50!black}

\theoremstyle{plain}
\newtheorem{theorem}{Theorem}[section]
\newtheorem{lemma}[theorem]{Lemma}

\newtheorem{corollary}[theorem]{Corollary}

\theoremstyle{definition}

\newtheorem{remark}[theorem]{Remark}

\newcommand{\R}{\mathbb{R}}
\newcommand{\N}{\mathbb{N}}
\newcommand{\eps}{\varepsilon}
\newcommand{\dx}{\,dx}
\newcommand{\norm}[1]{\left\|#1\right\|}
\newcommand{\abs}[1]{\left|#1\right|}
\newcommand{\inner}[2]{\langle #1, #2\rangle}

\DeclareMathOperator*{\espan}{span}

\title[An indefinite Schr\"odinger equation in the zero-mass case]{An indefinite Schr\"odinger equation\\ in the zero-mass case: a linking approach}

\author[A. Khatib]{Alireza Khatib}
\address{Departamento de Matem\'atica, Universidade Federal do Amazonas,
Manaus--AM, Brazil}
\email{alireza@ufam.edu.br}

\author[S. Mousavinasr]{Somayeh Mousavinasr}
\address{Departamento de Matem\'atica, Universidade Federal do Amazonas,
Manaus--AM, Brazil}
\email{somayeh@ufam.edu.br}

\thanks{The authors are grateful to CNPq  and to the Coordena\c{c}\~ao de Aperfei\c{c}oamento de Pessoal de N\'\i vel Superior (CAPES) of Brazil for their support.}

\makeatletter
\def\@setemails{}
\makeatother
\begin{document}

\begin{abstract}
We study the nonlinear Schr\"odinger equation
\[
-\Delta u + V(x)\,u = h(x)\, f(u)
\qquad \text{in } \R^N,\ N\geq 3,
\]
where the potential $V$ is allowed to change sign and the nonlinearity $f$ is asymptotically linear at infinity. The sign-changing potential makes the associated energy functional indefinite, while the asymptotically linear behaviour prevents the use of Ambrosetti--Rabinowitz type conditions. Moreover, the zero-mass framework introduces additional difficulties related to the lack of coercivity and compactness.

Using a quadratic-form decomposition constructed directly in the homogeneous Sobolev space $D^{1,2}(\R^N)$ and a variational linking argument, we obtain an appropriate splitting adapted to the Schr\"odinger form. We then establish the linking geometry of the associated energy functional and prove the Cerami compactness condition. As a consequence, we obtain a nontrivial weak solution characterised as a critical point of saddle type. Our results extend previous works on indefinite Schr\"odinger equations by treating asymptotically linear nonlinearities in a genuine zero-mass setting, without periodicity or coercivity assumptions on the potential.
\end{abstract}
\maketitle
\section{Introduction}\label{sec:intro}

We consider the nonlinear elliptic problem
\begin{equation*}\tag{P}\label{eq:P}
-\Delta u + V(x)\,u = g(x,u)
\qquad \text{in } \R^N,
\end{equation*}
where $N\geq3$, $u\in E:=D^{1,2}(\R^N)$, and the right-hand side has the multiplicative structure
\[
g(x,u)=h(x)f(u).
\]

The weight $h\colon\R^N\to\R$ is assumed to satisfy
\begin{itemize}
\item[$(h)$] $h\in L^\infty(\R^N)\cap L^{N/2}(\R^N)$ and
$h(x)>0$ for almost every $x\in\R^N$.
\end{itemize}

The potential $V\colon\R^N\to\R$ is assumed to satisfy:
\begin{itemize}
\item[$(V_1)$] $V\in L^{N/2}(\R^N)$ ;

\item[$(V_2)$] $\inf\sigma(L)<0$, where
\[
L:=-\Delta+V(x).
\]
\end{itemize}

Condition $(V_1)$ expresses a suitable averaged decay of the potential
at infinity and places problem~\eqref{eq:P} in the zero-mass framework.
It also ensures that the potential term defines a compact perturbation,
in the quadratic-form sense, of the Dirichlet form on
$D^{1,2}(\R^N)$. This setting is delicate from a variational viewpoint
because the associated energy functional is not coercive and standard
compactness properties may fail. Assumption $(V_2)$ guarantees the
existence of a negative direction for the quadratic form associated
with $L$, giving rise to an indefinite variational structure.

The nonlinearity $f\colon\R\to\R$ is assumed to be continuous and
asymptotically linear at infinity. More precisely, we require:
\begin{itemize}
\item[$(f_1)$] $f\in C(\R,\R)$ and
\[
\lim_{s\to0}\frac{f(s)}{s}=0;
\]

\item[$(f_2)$] there exists $a>0$ such that
\[
\lim_{|s|\to+\infty}\frac{f(s)}{s}=a,
\qquad
F(s):=\int_0^s f(t)\,dt\geq0;
\]
in particular,
\[
\frac{2F(s)}{s^2}\longrightarrow a
\qquad\text{as }|s|\to+\infty;
\]

\item[$(f_3)$] setting
\[
\mathcal Q(s):=\frac12 f(s)s-F(s),
\]
one has $\mathcal Q(s)>0$ for every $s\neq0$, and
\[
\lim_{|s|\to+\infty}\mathcal Q(s)=+\infty;
\]

\item[$(f_4)$] With the subspaces $E^-$, $E^0$, and $E^+$ constructed in
Section~\ref{sec:variational}, set
\[
X:=E^-\oplus E^0,
\qquad
Y:=E^+,
\]
and define
\[
Y_h:=
\left\{
u\in Y:
\int_{\R^N}h(x)uv\dx=0
\text{ for every }v\in X
\right\}.
\]
The constant $a$ in $(f_2)$ satisfies
\[
a>a_0,
\]
where
\begin{equation}\label{eq:a0}
a_0:=
\inf_{u\in Y_h\setminus\{0\}}
\frac{
\displaystyle\int_{\R^N}
\bigl(|\nabla u|^2+V(x)u^2\bigr)\dx
}{
\displaystyle\int_{\R^N}h(x)u^2\dx
}.
\end{equation}
\end{itemize}

As will follow from the quadratic-form construction in
Section~\ref{sec:variational}, the space $X$ is finite dimensional,
whereas $Y$ is infinite dimensional. Consequently, $Y_h$ is a closed
subspace of finite codimension in $Y$ and is therefore infinite
dimensional. Moreover, since $h>0$ almost everywhere and the quadratic
form is positive definite on $Y$, the constant $a_0$ in
\eqref{eq:a0} is well defined and satisfies
\[
0<a_0<+\infty.
\]

\subsection*{Background and motivation}

Problems of the form~\eqref{eq:P} arise naturally in mathematical
physics, particularly in the study of standing waves for nonlinear
Schr\"odinger equations and nonlinear scalar field models. Similar
nonlinear Schr\"odinger equations with general nonlinear terms were
also studied in~\cite{AzzolliniPomponio2009}. The variational treatment
of such equations goes back to the seminal work of Berestycki and
Lions~\cite{BerestyckiLions1983}, where the existence of ground-state
solutions for nonlinear scalar field equations was established.

When the potential $V$ changes sign, the associated energy functional
becomes indefinite: its quadratic part possesses both positive and
negative directions and is unbounded both from above and from below.
This rules out direct minimisation methods and prevents the direct
application of the classical mountain-pass theorem. To overcome this
difficulty, variational methods based on quadratic-form decompositions and
linking arguments have been developed. An important contribution in
this direction is the generalized linking theory of Kryszewski and
Szulkin~\cite{KryszewskiSzulkin1998}; see
also~\cite{CostaTehrani2003,FurtadoMaiaMedeiros2008,SzulkinWeth2009,EvequozWeth2012}.

Another important difficulty appears when the nonlinearity is
asymptotically linear at infinity. In this setting, the
Ambrosetti--Rabinowitz condition fails, and recovering compactness
becomes substantially more delicate. Various approaches based on
concentration--compactness arguments initiated by
Lions~\cite{Lions1984} and Cerami-type estimates have been developed to
overcome this obstruction; see, for
example,~\cite{Jeanjean1999,JeanjeanTanaka2002,LiuSuWeth2006,LiWang2011}.
See also~\cite{StuartZhou1999} for an early variational treatment of
asymptotically linear elliptic equations.

The present paper combines these two difficulties under the
integrability assumption
\[
V\in L^{N/2}(\R^N).
\]
This condition provides a zero-mass variational framework without
requiring pointwise convergence of $V(x)$ at infinity. In particular,
the potential term is a compact perturbation of the Dirichlet form,
while the essential spectrum of the corresponding Schr\"odinger
operator touches the origin. Consequently, the variational setting
lacks coercivity and presents nontrivial compactness difficulties.

Indefinite Schr\"odinger equations with asymptotically linear
nonlinearities have been treated mostly in the classical
$H^1(\R^N)$ framework, frequently under periodicity or spectral-gap
assumptions. In contrast, the present work is developed in the
homogeneous Sobolev space $D^{1,2}(\R^N)$, corresponding to a genuine
zero-mass setting. This requires a different variational structure and
complicates both the quadratic-form decomposition and the compactness
analysis.

To the best of our knowledge, the combination of an indefinite
quadratic form, an asymptotically linear nonlinearity, and the
zero-mass framework in $D^{1,2}(\R^N)$ has not previously been treated
by the linking approach considered here.

More recently, indefinite Schr\"odinger equations with asymptotically
linear nonlinearities and sign-changing potentials have continued to
attract considerable attention; see, for
instance,~\cite{GuZhou2019,Liu2013,ClappMorales2025}. Further
developments concerning indefinite potentials and asymptotically
linear nonlinearities may be found in~\cite{AlvesSoares2021}. These
works illustrate the continuing interest in the compactness issues
and linking structures arising in indefinite variational problems.
Periodic and asymptotically periodic indefinite Schr\"odinger
equations were investigated in~\cite{LiSzulkin2002}.

Related variational approaches in the null-mass setting were also
considered in~\cite{Khatib_Maia_2020}, where positive solutions for
nonlinear field equations in exterior domains were established.

The assumptions $(f_1)$--$(f_3)$ ensure that the nonlinearity remains
asymptotically linear while providing sufficient control over Cerami
sequences. In particular, the auxiliary function
\[
\mathcal Q(s)=\frac12 f(s)s-F(s)
\]
plays a fundamental role in the compactness analysis.
\subsection*{Variational strategy}

Our approach is based on a decomposition of the quadratic form directly in the homogeneous Sobolev space
\[
E=D^{1,2}(\R^N).
\]
Since the usual \(L^2\)-spectral decomposition of the Schr\"odinger operator does not automatically yield a decomposition of the whole space \(D^{1,2}(\R^N)\), we first consider an auxiliary weighted eigenvalue problem involving \(V^-\). This allows us to construct a finite-codimensional subspace \(W\subset E\) on which the quadratic form is coercive. We then use the Lax--Milgram theorem to modify the complementary finite-dimensional subspace and obtain a \(q\)-orthogonal decomposition
\[
E=E^-\oplus E^0\oplus E^+,
\]
where \(E^-\) and \(E^0\) are finite dimensional and \(q\) is coercive on \(E^+\).

Setting
\[
X:=E^-\oplus E^0,
\qquad
Y:=E^+,
\]
we choose a direction \(e\in Y_h\) satisfying the estimate required in assumption \((f_4)\). We then establish the linking geometry between a sphere in \(Y\) and a cylinder generated by \(X\) and \(e\). Finally, suitable Cerami estimates and weighted compactness arguments yield a nontrivial critical point of the associated energy functional.

The main abstract tool used in this paper is the following classical
finite-dimensional linking theorem; see Rabinowitz~\cite{Rabinowitz1978}.

\begin{theorem}[Linking theorem]\label{thm:linking}
Let
\(
E=X\oplus Y
\)
be a Banach space, where $X$ is finite dimensional. Fix
$e\in Y$ with $\norm{e}=1$. For $0<\rho<R$, set
\[
S_\rho
:=
\{u\in Y:\norm{u}=\rho\}
\]
and let
\[
\mathcal M:=X\oplus\R e,
\qquad
Q_R
:=
\left\{
x+te:
x\in X,\ t\geq0,\ \norm{x+te}\leq R
\right\}.
\]
Here $\partial_{\mathcal M}Q_R$ denotes the boundary of $Q_R$
relative to the finite-dimensional space $\mathcal M$. Define
\[
\Gamma
:=
\left\{
\gamma\in C(Q_R,E):
\gamma(u)=u
\text{ for every }u\in\partial_{\mathcal M}Q_R
\right\}.
\]
Let $I\in C^1(E,\R)$ and assume that, for some $\alpha>0$:
\begin{enumerate}
\item[(i)] 
\(
I(u)\geq\alpha \) for every $u\in S_\rho$;

\item[(ii)] 
$I(u)\leq0$
for every $u\in\partial_{\mathcal M}Q_R$;

\item[(iii)] $I$ satisfies the Cerami condition.
\end{enumerate}
Then the minimax level
\[
c:=\inf_{\gamma\in\Gamma}\max_{u\in Q_R}I(\gamma(u))
\]
satisfies $c\geq\alpha$, and there exists $u\in E$ such that
$I'(u)=0$
and
$I(u)=c$.
\end{theorem}

We recall that a functional $I\in C^1(E,\R)$ satisfies the Cerami
condition if every sequence $(u_n)\subset E$ such that
\[
I(u_n)\to c
\qquad\text{and}\qquad
(1+\|u_n\|)\|I'(u_n)\|_{E^*}\to0
\]
admits a strongly convergent subsequence in $E$. This compactness
condition was introduced by Cerami~\cite{Cerami1978}.

\subsection*{Main result}

Our main theorem is the following.

\begin{theorem}\label{thm:main}
Under assumptions $(h)$, $(V_1)$, $(V_2)$, and $(f_1)$--$(f_4)$,
problem~\eqref{eq:P} admits a nontrivial weak solution
\[
u\in D^{1,2}(\R^N).
\]
\end{theorem}

The remainder of the paper is organised as follows. In
Section~\ref{sec:variational}, we establish the variational framework
and construct the $q$-orthogonal decomposition
\[
E=E^-\oplus E^0\oplus E^+.
\]
Section~\ref{sec:linking} is devoted to verifying the linking geometry
of the energy functional. In Section~\ref{sec:cerami}, we prove the
Cerami compactness condition. Finally, Section~\ref{sec:proof}
combines these ingredients to prove Theorem~\ref{thm:main}.

\section{Variational setting}\label{sec:variational}

Let
\[
E:=D^{1,2}(\R^N)
=
\left\{
u\in L^{2^*}(\R^N):
\nabla u\in L^2(\R^N)
\right\},
\qquad
2^*:=\frac{2N}{N-2},
\]
endowed with the inner product
\[
(u,v)_E
:=
\int_{\R^N}\nabla u\cdot\nabla v\dx
\]
and the norm
\[
\norm{u}_E^2
=
\int_{\R^N}|\nabla u|^2\dx.
\]
It is well known that $E$ is a Hilbert space and that the Sobolev
embedding
\[
E\hookrightarrow L^{2^*}(\R^N)
\]
is continuous.

We first record the weighted compactness property that will be used
throughout the paper.

\begin{lemma}[Weighted compactness]\label{lem:weighted-compactness}
Let $b\in L^{N/2}(\R^N)$ with $b\geq0$. Then the embedding
\[
E\hookrightarrow L^2(\R^N,b(x)\,dx)
\]
is compact. Moreover, the operator $K_b:E\to E^*$ defined by
\[
\langle K_bu,v\rangle
:=
\int_{\R^N}b(x)u(x)v(x)\dx
\]
is compact.
\end{lemma}

\begin{proof}
Let $u_n\rightharpoonup u$ in $E$ and set $w_n:=u_n-u$.
Then $(w_n)$ is bounded in $L^{2^*}(\R^N)$ and
$w_n\to0$ in $L^2_{\mathrm{loc}}(\R^N)$. Choose nonnegative
$b_j\in L^\infty(\R^N)$ with compact support such that
\[
\norm{b-b_j}_{L^{N/2}}\longrightarrow0.
\]
For every $j$, the local compactness gives
\[
\int_{\R^N}b_j(x)|w_n|^2\dx\longrightarrow0
\qquad\text{as }n\to\infty.
\]
On the other hand, H\"older's inequality yields
\[
\int_{\R^N}|b-b_j||w_n|^2\dx
\leq
\norm{b-b_j}_{L^{N/2}}
\norm{w_n}_{L^{2^*}}^2.
\]
First letting $n\to\infty$ and then $j\to\infty$, we obtain
\[
\int_{\R^N}b(x)|u_n-u|^2\dx\longrightarrow0.
\]
This proves the compactness of the weighted embedding. Finally, for
$\norm{v}_E\leq1$, the weighted Cauchy--Schwarz inequality and the
continuous weighted embedding give
\[
\left|
\int_{\R^N}b(x)w_nv\dx
\right|
\leq
\left(\int_{\R^N}b(x)|w_n|^2\dx\right)^{1/2}
\left(\int_{\R^N}b(x)|v|^2\dx\right)^{1/2}
\leq
C\norm{w_n}_{L^2(b\,dx)}.
\]
Hence $K_bu_n\to K_bu$ in $E^*$, proving that $K_b$ is compact.
\end{proof}

\begin{corollary}\label{cor:nonlinear-compactness}
If $u_n\rightharpoonup u$ in $E$, then
\[
u_n\longrightarrow u
\qquad\text{in }L^2(\R^N,h(x)\,dx).
\]
Under assumptions $(f_1)$ and $(f_2)$, one also has
\[
f(u_n)\longrightarrow f(u)
\qquad\text{in }L^2(\R^N,h(x)\,dx),
\]
and the nonlinear operator $\mathcal N:E\to E^*$ defined by
\[
\langle\mathcal N(u),v\rangle
:=
\int_{\R^N}h(x)f(u)v\dx
\]
maps weakly convergent sequences in $E$ to strongly convergent
sequences in $E^*$.
\end{corollary}

\begin{proof}
The first assertion follows from
Lemma~\ref{lem:weighted-compactness} with $b=h$. Moreover,
assumptions $(f_1)$ and $(f_2)$ and the continuity of $f$ imply
$|f(s)|\leq C|s|$ for all $s\in\R$. The continuity of the Nemytskii
operator on the weighted $L^2$ space now gives the second assertion.
For completeness, every subsequence of $(u_n)$ has a further
subsequence converging almost everywhere to $u$ and dominated in
$L^2(h\,dx)$ by some function $G\in L^2(h\,dx)$. Thus
\[
|f(u_n)-f(u)|^2
\leq
2C^2\bigl(G^2+|u|^2\bigr)
\]
along this further subsequence, and the dominated convergence theorem,
together with the subsequence criterion, proves the asserted
$L^2(h\,dx)$ convergence. Finally,
\begin{align*}
\norm{\mathcal N(u_n)-\mathcal N(u)}_{E^*}
&\leq
C\norm{f(u_n)-f(u)}_{L^2(h\,dx)}
\longrightarrow0,
\end{align*}
which completes the proof.
\end{proof}

Define the symmetric bilinear form
\[
q(u,v)
:=
\int_{\R^N}
\bigl(\nabla u\cdot\nabla v+V(x)uv\bigr)\dx,
\qquad u,v\in E,
\]
and write $q(u):=q(u,u)$. By assumption $(V_1)$, H\"older's
inequality, and the Sobolev embedding,
\begin{align*}
\left|
\int_{\R^N}V(x)uv\dx
\right|
&\leq
\norm{V}_{L^{N/2}}
\norm{u}_{L^{2^*}}
\norm{v}_{L^{2^*}}\\
&\leq
C\norm{u}_E\norm{v}_E.
\end{align*}
Hence $q$ is a well-defined continuous symmetric bilinear form on
$E$.

Likewise, since $h\in L^{N/2}(\R^N)$,
\[
\int_{\R^N}h(x)u^2\dx
\leq
\norm{h}_{L^{N/2}}
\norm{u}_{L^{2^*}}^2
\leq
C\norm{u}_E^2.
\]
Furthermore, assumptions $(f_1)$ and $(f_2)$ imply that
\[
|f(s)|\leq C|s|,
\qquad
|F(s)|\leq Cs^2,
\qquad s\in\R.
\]
Consequently, the energy functional associated with
problem~\eqref{eq:P},
\begin{equation}\label{eq:functional}
I(u)
=
\frac12 q(u)
-
\int_{\R^N}h(x)F(u)\dx,
\qquad u\in E,
\end{equation}
is well defined and belongs to $C^1(E,\R)$; the continuity of its
nonlinear derivative follows from
Corollary~\ref{cor:nonlinear-compactness}. Its derivative is
\[
\langle I'(u),v\rangle
=
q(u,v)
-
\int_{\R^N}h(x)f(u)v\dx,
\qquad u,v\in E.
\]

\subsection*{Spectral properties of \texorpdfstring{$L$}{L}}

Under assumption $(V_1)$, apply
Lemma~\ref{lem:weighted-compactness} with $b=|V|$. It follows that the
potential term is relatively form-compact with respect to $-\Delta$.
Consequently, the Schr\"odinger operator
\[
L:=-\Delta+V(x)
\]
admits a self-adjoint form realisation in $L^2(\R^N)$ and
\[
\sigma_{\mathrm{ess}}(L)=[0,+\infty);
\]
see, for instance,
\cite{EgorovKondratiev1996,LiuSuWeth2006,LiWang2011}.

Moreover, since
\[
V^-\in L^{N/2}(\R^N),
\qquad
V^-(x):=\max\{0,-V(x)\},
\]
the Cwikel--Lieb--Rozenblum estimate implies that the negative
spectrum of $L$ consists of finitely many eigenvalues, counted with
multiplicity. Assumption $(V_2)$ ensures that this negative spectrum
is nonempty. Equivalently, by the variational characterisation of the
bottom of the spectrum, there exists $u\in H^1(\R^N)\subset E$ such
that
\begin{equation}\label{eq:negative-direction}
q(u)<0.
\end{equation}

The $L^2$-spectral decomposition of $L$ does not, by itself, provide a
decomposition of the whole space $D^{1,2}(\R^N)$, since an arbitrary
element of $D^{1,2}(\R^N)$ need not belong to $L^2(\R^N)$. We
therefore construct the required decomposition directly in $E$ by
using an auxiliary eigenvalue problem.

\subsection*{The auxiliary eigenvalue problem}

Consider
\begin{equation}\label{eq:auxV}
-\Delta\phi
=
\lambda V^-(x)\phi,
\qquad
\phi\in D^{1,2}(\R^N).
\end{equation}
Since $V^-\in L^{N/2}(\R^N)$,
Lemma~\ref{lem:weighted-compactness} gives the compact embedding
\[
E\hookrightarrow L^2(\R^N,V^-(x)\,dx)
\]
directly.

Consequently, problem~\eqref{eq:auxV} possesses a sequence of positive
eigenvalues
\[
0<\lambda_1\leq\lambda_2\leq\cdots,
\qquad
\lambda_j\longrightarrow+\infty,
\]
each of finite multiplicity, with corresponding eigenfunctions
$\phi_1,\phi_2,\ldots$ that may be chosen orthogonal with respect to
$(\cdot,\cdot)_E$; see~\cite{CostaTehrani2003}.

Setting
\[
\mathcal S_{n-1}:=\espan\{\phi_1,\ldots,\phi_{n-1}\},
\qquad
\mathcal S_0:=\{0\},
\]
the eigenvalues admit the variational characterisation
\[
\lambda_n
=
\inf_{\substack{
u\in \mathcal S_{n-1}^{\perp}\setminus\{0\}\\
\int_{\R^N}V^-(x)u^2\dx>0
}}
\frac{
\displaystyle\int_{\R^N}|\nabla u|^2\dx
}{
\displaystyle\int_{\R^N}V^-(x)u^2\dx
},
\]
where the orthogonality is taken with respect to
$(\cdot,\cdot)_E$.

Condition~\eqref{eq:negative-direction} gives
\[
\int_{\R^N}|\nabla u|^2\dx
+
\int_{\R^N}V^+(x)u^2\dx
<
\int_{\R^N}V^-(x)u^2\dx.
\]
In particular,
\[
\frac{
\displaystyle\int_{\R^N}|\nabla u|^2\dx
}{
\displaystyle\int_{\R^N}V^-(x)u^2\dx
}
<1,
\]
and therefore
\[
\lambda_1<1.
\]
Since $\lambda_j\to+\infty$, we may choose $K\in\N$ such that
\[
\lambda_{K-1}<2\leq\lambda_K.
\]
We set
\[
\mathcal S:=\mathcal S_{K-1}
=
\espan\{\phi_1,\ldots,\phi_{K-1}\}
\]
and
\[
W:=\mathcal S^\perp,
\]
where the orthogonal complement is taken with respect to
$(\cdot,\cdot)_E$. Notice that $\mathcal S$ is finite dimensional and
\[
E=\mathcal S\oplus W.
\]

\begin{lemma}\label{lem:norm-equiv}
Under assumptions $(V_1)$ and $(V_2)$, the restriction of $q$ to $W$
is positive definite and coercive. More precisely,
\[
\frac12\norm{w}_E^2
\leq
q(w)
\leq
C\norm{w}_E^2
\qquad
\text{for every }w\in W
\]
and some constant $C>0$.
\end{lemma}

\begin{proof}
The continuity of $q$ gives
\[
|q(w)|
\leq
C\norm{w}_E^2
\qquad
\text{for every }w\in E,
\]
and hence, in particular, the required upper bound on $W$.

For the lower bound, let $w\in W=\mathcal S_{K-1}^{\perp}$. By the variational
characterisation of $\lambda_K$,
\[
\lambda_K
\int_{\R^N}V^-(x)w^2\dx
\leq
\int_{\R^N}|\nabla w|^2\dx.
\]
Since $\lambda_K\geq2$, it follows that
\[
\int_{\R^N}V^-(x)w^2\dx
\leq
\frac12
\int_{\R^N}|\nabla w|^2\dx.
\]
Using $V=V^+-V^-$, we obtain
\begin{align*}
q(w)
&=
\int_{\R^N}|\nabla w|^2\dx
+
\int_{\R^N}V^+(x)w^2\dx
-
\int_{\R^N}V^-(x)w^2\dx\\
&\geq
\int_{\R^N}|\nabla w|^2\dx
-
\int_{\R^N}V^-(x)w^2\dx\\
&\geq
\frac12
\int_{\R^N}|\nabla w|^2\dx
=
\frac12\norm{w}_E^2.
\end{align*}
This proves that $q$ is positive definite and coercive on $W$.
\end{proof}

\subsection*{Decomposition of \texorpdfstring{$E$}{E}}

We now construct a decomposition of $E$ that is orthogonal with
respect to $q$. Although
\[
E=\mathcal S\oplus W
\]
is an orthogonal decomposition with respect to $(\cdot,\cdot)_E$, it
need not be orthogonal with respect to $q$. We therefore modify the
finite-dimensional component $\mathcal S$.

For each $s\in\mathcal S$, consider the continuous linear functional on $W$
defined by
\[
w\longmapsto-q(s,w).
\]
Since the restriction of $q$ to $W$ is continuous and coercive,
Lemma~\ref{lem:norm-equiv} and the Lax--Milgram theorem imply that
there exists a unique element $T(s)\in W$ such that
\begin{equation}\label{eq:T-definition}
q(T(s),w)
=
-q(s,w)
\qquad
\text{for every }w\in W.
\end{equation}
The mapping
\[
T:\mathcal S\longrightarrow W
\]
is linear and continuous.

Define
\[
Z
:=
\{s+T(s):s\in\mathcal S\}.
\]
The space $Z$ is finite dimensional. Moreover, by
\eqref{eq:T-definition},
\[
q(s+T(s),w)=0
\qquad
\text{for every }s\in\mathcal S,\ w\in W.
\]
Thus
\begin{equation}\label{eq:ZW-orth}
q(z,w)=0
\qquad
\text{for every }z\in Z,\ w\in W.
\end{equation}

We claim that
\[
E=Z\oplus W.
\]
Indeed, if $u\in E$, then, using $E=\mathcal S\oplus W$, we may write
\[
u=s+w
\qquad
\text{with }s\in\mathcal S,\quad w\in W.
\]
Consequently,
\[
u
=
\bigl(s+T(s)\bigr)
+
\bigl(w-T(s)\bigr),
\]
where
\[
s+T(s)\in Z,
\qquad
w-T(s)\in W.
\]
Hence $E=Z+W$. To see that the sum is direct, suppose that
$s+T(s)\in W$. Since $s\in\mathcal S$, $T(s)\in W$, and
$E=\mathcal S\oplus W$, it follows that $s=0$ and therefore $T(s)=0$.
Thus
\[
Z\cap W=\{0\},
\]
and the claim follows.

Since $Z$ is finite dimensional and $q|_Z$ is a symmetric bilinear
form, finite-dimensional spectral theory provides a
$q$-orthogonal decomposition
\[
Z=E^-\oplus E^0\oplus\widetilde E^+,
\]
such that $q$ is negative definite on $E^-$, vanishes on $E^0$, and
is positive definite on $\widetilde E^+$. More precisely,
\[
q(z^-,z^-)<0
\quad\text{for }z^-\in E^-\setminus\{0\},
\]
\[
q(z^0,z)=0
\quad\text{for }z^0\in E^0,\ z\in Z,
\]
and
\[
q(z^+,z^+)>0
\quad\text{for }z^+\in\widetilde E^+\setminus\{0\}.
\]

We now set
\[
E^+:=\widetilde E^+\oplus W.
\]
In view of \eqref{eq:ZW-orth}, this sum is $q$-orthogonal and $q$ is
positive definite on $E^+$. Since $q$ is coercive on $W$ and
$\widetilde E^+$ is finite dimensional, there exists $c_+>0$ such
that
\[
q(u)\geq c_+\norm{u}_E^2
\qquad
\text{for every }u\in E^+.
\]

We have therefore obtained the $q$-orthogonal decomposition
\begin{equation}\label{eq:tripledecomp}
E
=
E^-\oplus E^0\oplus E^+,
\end{equation}
where $E^-$ and $E^0$ are finite dimensional and $E^+$ is infinite
dimensional.

We finally verify that $E^-$ is nontrivial. By
\eqref{eq:negative-direction}, there exists $u\in E$ with $q(u)<0$.
Using $E=Z\oplus W$, write
\[
u=z+w,
\qquad z\in Z,\quad w\in W.
\]
By \eqref{eq:ZW-orth},
\[
q(u)=q(z)+q(w).
\]
Since $q(w)\geq0$ and $q(u)<0$, we have
\[
q(z)<0.
\]
Thus $q|_Z$ possesses a negative direction, and consequently
\[
E^-\neq\{0\}.
\]

For
\[
u=u^-+u^0+u^+,
\qquad
v=v^-+v^0+v^+,
\]

define
\[
\langle u,v\rangle_*
:=
-q(u^-,v^-)
+
(u^0,v^0)_E
+
q(u^+,v^+).
\]
This is an inner product on $E$. We denote its induced norm by
$\norm{\cdot}$; explicitly,
\begin{equation}\label{eq:equivalent-norm}
\norm{u}^2
=
-q(u^-)
+
\norm{u^0}_E^2
+
q(u^+).
\end{equation}
The finite dimensionality of $E^-$ and $E^0$, together with the
coercivity of $q$ on $E^+$, shows that this norm is equivalent to the
standard norm of $D^{1,2}(\R^N)$.

With respect to decomposition~\eqref{eq:tripledecomp}, the functional
\eqref{eq:functional} takes the form
\begin{equation}\label{eq:I-decomposed}
I(u)
=
\frac12\norm{u^+}^2
-
\frac12\norm{u^-}^2
-
\int_{\R^N}h(x)F(u)\dx,
\qquad
u=u^-+u^0+u^+.
\end{equation}

Finally, set
\[
X:=E^-\oplus E^0,
\qquad
Y:=E^+.
\]
Then $X$ is finite dimensional and $Y$ is infinite dimensional.

To justify the subspace appearing in assumption $(f_4)$, let
$\chi_1,\ldots,\chi_m$ be a basis of $X$ and define
\[
\ell_j(u)
:=
\int_{\R^N}h(x)u(x)\chi_j(x)\dx,
\qquad u\in Y.
\]
Each $\ell_j$ is a continuous linear functional on $Y$. Therefore,
\[
Y_h
=
\bigcap_{j=1}^m\ker\ell_j
=
\left\{
u\in Y:
\int_{\R^N}h(x)uv\dx=0
\text{ for every } v\in X
\right\}
\]
is a closed subspace of finite codimension in $Y$. In particular,
$Y_h$ is infinite dimensional.

Moreover, for every $u\in Y$,
\[
q(u)=\norm{u}^2
\]
and
\[
\int_{\R^N}h(x)u^2\dx
\leq C\norm{u}^2.
\]
Since $h>0$ almost everywhere, the denominator in the definition of
$a_0$ is positive for every nonzero $u\in Y_h$. Consequently, the
constant $a_0$ introduced in $(f_4)$ is well defined and satisfies
\[
0<a_0<+\infty.
\]
\section{Linking geometry}\label{sec:linking}

In this section we verify that the functional $I$ has the geometric structure required by Theorem \ref{thm:linking}. We set
\[
X \;:=\; E^{-}\oplus E^{0}, \qquad Y \;:=\; E^{+}.
\]
Then $X$ is finite dimensional, while $Y$ is infinite dimensional, as established in Section~\ref{sec:variational}.
We first show that the functional is positive on a small sphere in $Y$.

\begin{lemma}\label{lem:pos}
There exist $\rho>0$ and $\alpha>0$ such that
\[
I(u)\;\geq\;\alpha \qquad\text{for every } u\in Y \text{ with } \norm{u}=\rho.
\]
\end{lemma}

\begin{proof}
For $u\in Y$ the decomposition~\eqref{eq:I-decomposed} reduces to
\[
I(u)\;=\;\frac{1}{2}\norm{u}^{2} - \int_{\R^N}h(x)\,F(u)\dx.
\]

Assumption $(f_1)$ gives $f(s)/s\to 0$ as $s\to 0$, and combined with $(f_2)$ this implies that for every $\eps>0$ there exists $C_{\eps}>0$ such that
\[
\abs{F(s)} \;\leq\; \eps\,s^{2} + C_{\eps}\,\abs{s}^{2^*}, \qquad s\in\R.
\]
 Using Hölder's inequality together with 
$h\in L^\infty(\R^N)\cap L^{N/2}(\R^N)$
and the Sobolev embedding $D^{1,2}(\R^N)\hookrightarrow L^{2^{*}}(\R^N)$, we obtain
\[
\int_{\R^N}h(x)\,F(u)\dx \;\leq\; C_{1}\eps\,\norm{u}^{2} + C_{2}\,\norm{u}^{2^*}.
\]
Therefore
\[
I(u)\;\geq\;\Bigl(\tfrac{1}{2}-C_{1}\eps\Bigr)\norm{u}^{2}-C_{2}\norm{u}^{2^*}.
\]
Choosing $\eps$ small enough, we conclude that $I(u)\geq c_{1}\norm{u}^{2}-c_{2}\norm{u}^{2^*}$. Since $2^*>2$, there exist $\rho>0$ and $\alpha>0$ such that $I(u)\geq\alpha$ whenever $\norm{u}=\rho$.
\end{proof}
In view of $(f_4)$, we have $a>a_0$. Fix $\eps>0$ sufficiently
small such that
\[
a_\eps:=a-\eps>a_0.
\]
By the definition of $a_0$, there exists
$e_0\in Y_h\setminus\{0\}$ such that
\[
a_0\int_{\R^N}h(x)e_0^2\dx
\leq
\norm{e_0}^2
\leq
a_\eps\int_{\R^N}h(x)e_0^2\dx.
\]
After normalising $e_0$, we obtain $e\in Y_h$ satisfying
$\norm{e}=1$ and
\begin{equation}\label{eq:e-bound}
1=\norm{e}^2
\leq
a_\eps\int_{\R^N}h(x)e^2\dx.
\end{equation}

For $\rho$ as in Lemma~\ref{lem:pos} and $R>\rho$, define
\[
S_\rho:=\{u\in Y:\norm{u}=\rho\},
\qquad
\mathcal M:=X\oplus\R e,
\qquad
Q_R:=\{u=v+te:v\in X,\ t\geq0,\ \norm{u}\leq R\}.
\]
We denote by $\partial_{\mathcal M}Q_R$ the boundary of $Q_R$
relative to $\mathcal M$. We now show that the functional is
nonpositive on this boundary.

\begin{lemma}\label{lem:neg}
There exists $R>\rho$ such that
\[
I(u)\leq0
\qquad\text{for every }u\in\partial_{\mathcal M}Q_R.
\]
\end{lemma}

\begin{proof}
Let $u\in\partial_{\mathcal M}Q_R$. If $u=v\in X$, then
$v=v^-+v^0$, and \eqref{eq:I-decomposed} gives
\[
I(v)
=
-\frac12\norm{v^-}^2
-\int_{\R^N}h(x)F(v(x))\dx
\leq0,
\]
because $F\geq0$ by $(f_2)$.

It remains to consider the spherical part of
$\partial_{\mathcal M}Q_R$.
Since $e\in Y_h$, we have
\[
\int_{\R^N}h(x)e(x)v(x)\dx=0
\qquad\text{for every }v\in X.
\]
Moreover, decomposition~\eqref{eq:tripledecomp} is orthogonal with
respect to the quadratic form $q$. Therefore, for
$z=v+te\in\mathcal M$,
\begin{align}
q(z)-a\int_{\R^N}h(x)z^2\dx
&=
-\norm{v^-}^2
-a\int_{\R^N}h(x)v(x)^2\dx \notag\\
&\quad
+t^2\left(
1-a\int_{\R^N}h(x)e^2\dx
\right).
\label{eq:negative-on-M}
\end{align}
Since $a>a_\eps$ and \eqref{eq:e-bound} holds, we have
\[
a\int_{\R^N}h(x)e^2\dx>1.
\]
Consequently,
\[
q(z)-a\int_{\R^N}h(x)z^2\dx<0
\qquad\text{for every }z\in \mathcal M \setminus\{0\}.
\]
Because $\mathcal M$  is finite dimensional, its unit sphere is compact. Hence
there exists $\delta>0$ such that
\begin{equation}\label{eq:uniform-negative}
q(w)-a\int_{\R^N}h(x)w^2\dx
\leq-\delta
\qquad
\text{for every }w\in \mathcal M,\ \norm{w}=1.
\end{equation}

We claim that
\begin{equation}\label{eq:uniform-asymptotic}
\int_{\R^N}h(x)
\left(
\frac{2F(Rw)}{R^2}-aw^2
\right)\dx
\longrightarrow0
\qquad\text{as }R\to\infty,
\end{equation}
uniformly for $w\in \mathcal M$ with $\norm{w}=1$.

Indeed, if the convergence were not uniform, there would exist
$R_n\to\infty$ and $w_n\in \mathcal M$, with $\norm{w_n}=1$, such that the
expression in \eqref{eq:uniform-asymptotic} does not converge to zero.
Since $\mathcal M$ is finite dimensional, after passing to a subsequence,
\[
w_n\longrightarrow w
\qquad\text{in }\mathcal M
\]
and almost everywhere in $\R^N$. By $(f_2)$,
\[
\frac{2F(R_nw_n(x))}{R_n^2}
-aw_n(x)^2
\longrightarrow0
\qquad\text{for almost every }x\in\R^N.
\]
At points where $w(x)=0$, this follows from the estimate
$|F(s)|\leq Cs^2$.

Let $\zeta_1,\ldots,\zeta_m$ be a basis of $\mathcal M$. By equivalence of
norms on the finite-dimensional space $\mathcal M$,
\[
|w_n(x)|^2
\leq
C\sum_{j=1}^m|\zeta_j(x)|^2.
\]
The right-hand side is integrable with respect to $h(x)\,dx$.
Therefore, the dominated convergence theorem proves
\eqref{eq:uniform-asymptotic}.

Now let $u$ belong to the spherical part of
$\partial_{\mathcal M}Q_R$. Since
$u\in \mathcal M$ and $\norm{u}=R$, we may write
\[
u=Rw,
\qquad
w\in \mathcal M,
\qquad
\norm{w}=1.
\]
Using \eqref{eq:uniform-negative} and
\eqref{eq:uniform-asymptotic}, we obtain, uniformly in $w$,
\begin{align*}
\frac{I(Rw)}{R^2}
&=
\frac12q(w)
-\int_{\R^N}h(x)\frac{F(Rw)}{R^2}\dx\\
&=
\frac12
\left(
q(w)-a\int_{\R^N}h(x)w^2\dx
\right)
+o(1)\\
&\leq
-\frac{\delta}{2}+o(1).
\end{align*}
Thus \(I(u)\leq0\) on the spherical part of
$\partial_{\mathcal M}Q_R$ for all sufficiently large $R$. Together
with the estimate on the base of $Q_R$,
this completes the proof.
\end{proof}

We now verify the linking structure associated with the sets $S_\rho$
and $Q_R$.
\begin{lemma}\label{lem:linking}
The sets $S_\rho$ and $\partial_{\mathcal M}Q_R$ are linked in $E$.
\end{lemma}
\begin{proof}
This follows from the standard linking geometry associated with the decomposition
$E=X\oplus Y$, where $X$ is finite dimensional and $Y$ is infinite dimensional. 
Indeed, $S_\rho\subset Y$ is a sphere of radius $\rho$, while
$Q_R\subset\mathcal M=X\oplus\mathbb{R}e$ is a half-cylinder of
radius $R>\rho$. Hence every continuous map
$\gamma:Q_R\to E$ satisfying
$\gamma(u)=u$ on $\partial_{\mathcal M}Q_R$ has
$\gamma(Q_R)\cap S_\rho\neq\varnothing$; see
Rabinowitz~\cite{Rabinowitz1978}.
\end{proof}

Combining Lemmas~\ref{lem:pos},~\ref{lem:neg}, and~\ref{lem:linking}, we see that $I$ satisfies the geometric hypotheses (i)--(ii) of Theorem~\ref{thm:linking}.

\section{The Cerami condition}\label{sec:cerami}

In this section we show that $I$ satisfies the Cerami condition. We split the argument into two lemmas, dealing respectively with boundedness and strong convergence of Cerami sequences.

\begin{lemma}\label{lem:bdd}
Let $(u_{n})\subset E$ be a Cerami sequence for $I$ at level $c$:
\[
I(u_{n})\to c, \qquad (1+\norm{u_{n}})\,\norm{I'(u_{n})}_{E^{*}}\to 0.
\]
Then $(u_{n})$ is bounded in $E$.
\end{lemma}

\begin{proof}
Suppose, for contradiction, that $\norm{u_{n}}\to+\infty$, and define
\[
v_{n} \;:=\; \frac{u_{n}}{\norm{u_{n}}}, \qquad \norm{v_{n}}=1.
\]
Up to a subsequence, $v_{n}\rightharpoonup v$ in $E$, $v_{n}\to v$ in $L^{2}_{\mathrm{loc}}(\R^N)$, and $v_{n}\to v$ almost everywhere in $\R^N$.

\medskip
\noindent\emph{Case 1: $v\not\equiv 0$.} Let $\Omega:=\{x\in\R^N : v(x)\neq 0\}$, which has positive measure. Then for $x\in\Omega$,
\[
\abs{u_{n}(x)} \;=\; \norm{u_{n}}\,\abs{v_{n}(x)} \;\to\; +\infty.
\]
By $(f_3)$, $\mathcal Q(s)=\tfrac{1}{2}f(s)s-F(s)\to+\infty$ as $\abs{s}\to\infty$, hence $h(x)\,\mathcal Q(u_{n}(x))\to+\infty$ for every $x\in\Omega$ (recall $h>0$ a.e.). Fatou's lemma gives
\[
\liminf_{n\to\infty}\int_{\R^N}h(x)\,\mathcal Q(u_{n}(x))\dx \;=\; +\infty.
\]
On the other hand, since $(u_{n})$ is a Cerami sequence,
\[
\int_{\R^N}h(x)\,\mathcal Q(u_{n})\dx \;=\; I(u_{n}) - \tfrac{1}{2}\inner{I'(u_{n})}{u_{n}} \;=\; c + o(1),
\]
which yields a contradiction.

\medskip
\noindent\emph{Case 2: $v\equiv0$.}
With respect to the decomposition~\eqref{eq:tripledecomp}, write
\[
v_n=v_n^++v_n^0+v_n^-.
\]
Since $v_n\rightharpoonup0$ in $E$ and $E^0$ is finite dimensional,
\[
v_n^0\longrightarrow0
\qquad\text{strongly in }E.
\]

Define
\[
g(s):=
\begin{cases}
\dfrac{f(s)}{s},&s\neq0,\\[1ex]
0,&s=0.
\end{cases}
\]
By $(f_1)$, $(f_2)$, and the continuity of $f$, the function $g$ is
bounded on $\R$.
By Lemma~\ref{lem:weighted-compactness}, the embedding
\[
E\hookrightarrow L^2(\R^N,h(x)\,dx)
\]
is compact. Therefore, the weak convergence $v_n\rightharpoonup0$ in $E$ gives
\[
\int_{\R^N}h(x)|v_n|^2\dx\longrightarrow0.
\]
Set
\[
\eta_n:=v_n^+-v_n^-.
\]
The sequence $(\eta_n)$ is bounded in $E$ and hence also in
$L^2(\R^N,h(x)\,dx)$. Consequently,
\[
\left|
\int_{\R^N}h(x)g(u_n)v_n\eta_n\dx
\right|
\leq
C
\left(\int_{\R^N}h(x)|v_n|^2\dx\right)^{1/2}
\left(\int_{\R^N}h(x)|\eta_n|^2\dx\right)^{1/2}
\longrightarrow0.
\]

On the other hand, the Cerami condition gives
\[
\frac{
\left\langle I'(u_n),u_n^+-u_n^-\right\rangle
}{
\norm{u_n}^2
}
\longrightarrow0.
\]
Using the $q$-orthogonality of the decomposition, we obtain
\begin{align*}
\frac{
\left\langle I'(u_n),u_n^+-u_n^-\right\rangle
}{
\norm{u_n}^2
}
&=
\norm{v_n^+}^2+\norm{v_n^-}^2\\
&\quad-
\int_{\R^N}h(x)g(u_n)v_n
\bigl(v_n^+-v_n^-\bigr)\dx.
\end{align*}
It follows that
\[
\norm{v_n^+}^2+\norm{v_n^-}^2\longrightarrow0.
\]
Together with $\norm{v_n^0}\to0$, this yields
\[
1=\norm{v_n}^2
=
\norm{v_n^+}^2+\norm{v_n^0}^2+\norm{v_n^-}^2
\longrightarrow0,
\]
which is a contradiction.

In both cases we reach a contradiction, so $(u_{n})$ must be bounded in $E$.
\end{proof}
\begin{lemma}\label{lem:strong}
Every bounded Cerami sequence for $I$ admits a strongly convergent subsequence in $E$.
\end{lemma}

\begin{proof}
Let $(u_n)\subset E$ be a bounded Cerami sequence. Then, up to a subsequence,
\[
u_n\rightharpoonup u
\qquad\text{in }E=D^{1,2}(\R^N),
\]
and
\[
u_n(x)\to u(x)
\qquad\text{a.e. in }\R^N.
\]
Since $(u_n)$ is bounded in $E$, the Sobolev embedding also gives
\[
u_n\rightharpoonup u
\qquad\text{in }L^{2^*}(\R^N).
\]

Set $w_n:=u_n-u$. We first observe that
\begin{equation}\label{eq:weighted-conv}
\int_{\R^N}h(x)|w_n|^2\dx\longrightarrow0.
\end{equation}
Indeed, for every $R>0$,
\[
\int_{\R^N}h(x)|w_n|^2\dx
=
\int_{B_R}h(x)|w_n|^2\dx
+
\int_{\R^N\setminus B_R}h(x)|w_n|^2\dx.
\]
Since
\[
D^{1,2}(\R^N)\hookrightarrow L^2(B_R)
\]
compactly and $h\in L^\infty(\R^N)$, we have
\[
\int_{B_R}h(x)|w_n|^2\dx
\leq
\|h\|_\infty\|w_n\|_{L^2(B_R)}^2
\longrightarrow0.
\]
On the other hand, H\"older's inequality and the Sobolev embedding give
\[
\int_{\R^N\setminus B_R}h(x)|w_n|^2\dx
\leq
\|h\|_{L^{N/2}(\R^N\setminus B_R)}
\|w_n\|_{L^{2^*}}^2.
\]
Since $(w_n)$ is bounded in $L^{2^*}(\R^N)$ and
$h\in L^{N/2}(\R^N)$, the last expression is uniformly small for
large $R$. This proves \eqref{eq:weighted-conv}.

By assumptions $(f_1)$ and $(f_2)$ and the continuity of $f$, there exists
$C>0$ such that
\[
|f(s)|\leq C|s|
\qquad\text{for every }s\in\R.
\]
Consequently, $(f(u_n))$ is bounded in $L^2(\R^N,h(x)\,dx)$, and
\eqref{eq:weighted-conv} yields
\begin{equation}\label{eq:keyconv}
\int_{\R^N}h(x)f(u_n)(u_n-u)\dx\longrightarrow0.
\end{equation}
The analogous convergence holds for the term involving $f(u)$.

With respect to the decomposition \eqref{eq:tripledecomp}, write
\[
w_n=w_n^++w_n^0+w_n^-.
\]
Since $E^0$ is finite dimensional and $w_n^0\rightharpoonup0$ in $E^0$,
we have
\begin{equation}\label{eq:zero-conv}
w_n^0\longrightarrow0
\qquad\text{in }E.
\end{equation}

Now set
\[
\xi_n:=w_n^+-w_n^-.
\]
Since $\xi_n\rightharpoonup0$ in $E$, the same weighted compactness
argument used in \eqref{eq:weighted-conv} gives
\[
\xi_n\longrightarrow0
\qquad\text{in }L^2(\R^N,h(x)\,dx).
\]
Moreover, because $(u_n)$ is a bounded Cerami sequence,
\[
I'(u_n)\longrightarrow0
\qquad\text{in }E^*.
\]
Thus,
\[
\left\langle I'(u_n)-I'(u),\xi_n\right\rangle\longrightarrow0.
\]
On the other hand, by the orthogonality of the decomposition,
\begin{align*}
\left\langle I'(u_n)-I'(u),\xi_n\right\rangle
&=
\|w_n^+\|^2+\|w_n^-\|^2\\
&\quad-
\int_{\R^N}h(x)
\bigl(f(u_n)-f(u)\bigr)
\bigl(w_n^+-w_n^-\bigr)\dx.
\end{align*}
The last integral converges to zero by
Corollary~\ref{cor:nonlinear-compactness}; alternatively, this follows
from the boundedness of $f(u_n)-f(u)$ in
$L^2(\R^N,h(x)\,dx)$ and the strong convergence of $\xi_n$ in the
same weighted space. Therefore,
\[
\|w_n^+\|^2+\|w_n^-\|^2\longrightarrow0.
\]
Combining this with \eqref{eq:zero-conv}, we obtain
\[
\|u_n-u\|=\|w_n\|\longrightarrow0.
\]
Hence $u_n\to u$ strongly in $E$.
\end{proof}

Combining Lemmas~\ref{lem:bdd} and~\ref{lem:strong},
we conclude that the functional $I$ satisfies the Cerami condition.

\section{Proof of the main result}\label{sec:proof}

We are now in position to prove Theorem~\ref{thm:main}.

\begin{proof}[Proof of Theorem~\ref{thm:main}]
With $X=E^{-}\oplus E^{0}$ and $Y=E^{+}$, the space $E$ admits the splitting $E=X\oplus Y$ with $X$ finite dimensional and $Y$ infinite dimensional. We verify the hypotheses of Theorem~\ref{thm:linking} for the energy functional $I$ defined by~\eqref{eq:functional}.
\begin{enumerate}
\item[\emph{(i)}] By Lemma~\ref{lem:pos}, there exist $\rho>0$ and $\alpha>0$ such that $I(u)\geq\alpha$ for every $u\in S_\rho=\{u\in Y:\norm{u}=\rho\}$.
\item[\emph{(ii)}] By Lemma~\ref{lem:neg}, there exists $R>\rho$ such that $I(u)\leq 0$ for every $u\in\partial_{\mathcal M}Q_R$, where $Q_R$ is built in $\mathcal M=X\oplus\R e$ from the fixed direction $e\in Y_h$ with $\norm{e}=1$ provided by~\eqref{eq:e-bound}.
 \item[\emph{(iii)}] By Lemmas~\ref{lem:bdd} and~\ref{lem:strong}, the functional $I$ satisfies the Cerami condition.
\end{enumerate}
Theorem~\ref{thm:linking} therefore yields a critical point
$u\in E$ of $I$ at some level $c\geq\alpha$. In particular, $u$ is a weak solution of~\eqref{eq:P}. Since $I(0)=0$ while $I(u)=c\geq\alpha>0$, we have $u\not\equiv 0$, completing the proof.
\end{proof}

\begin{remark}
The variational framework developed in this paper strongly relies on the fact that the nonpositive space
$E^{-}\oplus E^{0}$ is finite dimensional, which allows the use of the classical linking geometry.
Nevertheless, the quadratic-form decomposition employed here also suggests a possible extension to the periodic setting,
where both positive and negative spectral subspaces become infinite dimensional.
In that case, the present finite-dimensional linking argument should be replaced by an abstract infinite-dimensional linking framework,
such as those developed by Kryszewski--Szulkin~\cite{KryszewskiSzulkin1998}
or Maia--Soares~\cite{MaiaSoares2019}.
We intend to investigate this direction in a future work.
\end{remark}
\section*{Declaration of Generative AI Use}

During the preparation of this manuscript, the authors used ChatGPT 
(OpenAI, GO) solely for language refinement, grammatical 
correction, and improvement of clarity and organization. The tool was 
not used to generate the mathematical results, proofs, or scientific 
conclusions. All AI-assisted content was carefully reviewed and verified 
by the authors, who confirm the originality and accuracy of the manuscript 
and take full responsibility for its integrity, including the accuracy 
of all references. The authors have reviewed the applicable terms of use 
and confirm that the use of the tool is suitable for publication.
\bibliographystyle{plain}
\bibliography{bibliography}
\end{document}